\documentclass[11pt,a4paper]{amsart}

\usepackage[margin=0.95in]{geometry}
\usepackage{amsmath,amssymb,amsthm}
\usepackage{hyperref}

\newtheorem{theorem}{Theorem}[section]
\newtheorem{lemma}[theorem]{Lemma}
\newtheorem{proposition}[theorem]{Proposition}

\theoremstyle{definition}

\theoremstyle{remark}
\newtheorem{remark}[theorem]{Remark}

\newcommand{\rk}{\operatorname{rk}}
\DeclareFontFamily{U}{wncyr}{}
\DeclareFontShape{U}{wncyr}{m}{n}{<5><6><7><8><9>gen*wncyr <10->wncyr10}{}
\DeclareSymbolFont{cyrletters}{U}{wncyr}{m}{n}
\DeclareMathSymbol{\Sha}{\mathalpha}{cyrletters}{"58}

\title{On the existential rank of the field of rational numbers}

\author{Arno Fehm}
\address{Technische Universit\"at Dresden, Fakult\"at Mathematik, Institut f\"ur Algebra, 01062 Dresden, Germany}
\email{arno.fehm@tu-dresden.de}
\author{Guang Hu}
\address{The Mathematics School, Shandong University, 27 Shanda Nanlu, Jinan, Shandong, P.~R.~China}
\address{Faculty of Mathematics, Technische Universit\"at Dresden, 01062 Dresden, Germany}
\email{202490000031@sdu.edu.cn}
\email{huguang@mail.ustc.edu.cn}
\email{guang.hu@mailbox.tu-dresden.de}
\date{}

\begin{document}

\begin{abstract}
Using the recent results of Bhargava--Burungale,
we show that the field of rational numbers has finite existential rank:
there is $N$ such that for every $n$, every diophantine subset of $\mathbb{Q}^n$ has a definition with at most $N$ existential quantifiers.
Assuming the correctness of further recent results, we also obtain a new lower bound for $N$.
\end{abstract}

\maketitle

\section{Introduction}

\noindent
The celebrated Davis--Putnam--Robinson--Matiyasevich theorem \cite{DPRM}
states that the diophantine subsets of $\mathbb{Z}^n$ are precisely the computably enumerable ones.
The existence of a universal computably enumerable set thus implies the existence of a bound $N_{\mathbb{Z}}$ such that every diophantine set $D\subseteq\mathbb{Z}$ has a definition by an existential formula with at most $N_\mathbb{Z}$ quantifiers,
and due to the existence of polynomial pairing functions,
i.e.~$g\in\mathbb{Z}[X,Y]$ such that the map $g\colon\mathbb{Z}^2\rightarrow\mathbb{Z}$ is injective, the same bound then works for every diophantine set $D\subseteq\mathbb{Z}^n$.

Very recent works established that $\mathbb{Z}$ is diophantine in $\mathbb{Q}$
and therefore similarly the diophantine subsets of $\mathbb{Q}^n$ are precisely the computably enumerable ones \cite{HTPQ,Glazer,BB,KPV}.
It also implies the existence of a bound $N_\mathbb{Q}$ such that every diophantine set $D\subseteq\mathbb{Q}$
has a definition by an existential formula with at most $N_\mathbb{Q}$ quantifiers \cite[Proposition 8.22]{DDF},
and it had been observed (see \cite[Theorem 4.6]{Pasten}, \cite[\S2(2)]{KPV}) that while this implies the existence
of an analogous bound for diophantine subsets of $\mathbb{Q}^n$, for each fixed $n$,
and getting the {\em same} bound for every $n$ would follow from an injective polynomial map $\mathbb{Q}^2\rightarrow\mathbb{Q}$,
the question (by Harvey Friedman) for the existence of such a polynomial is open
cf.~\cite[Remark~10]{Cornelissen}, \cite{Poonen}, \cite{PastenInjections}, \cite[Corollary 8.24]{DDF}.

The goal of this short note is to prove the existence of such a uniform upper bound,
and to improve the known lower bound.
We adapt the notation from \cite{DDF}:
For a field $k$ and a set $D\subseteq k^n$,
let $\rk_k^\exists(D)$ be the infimum over $m$ such that
$D=\{\mathbf{x}\in k^n: k\models\exists y_1,\dots,y_m\theta(\mathbf{x},\mathbf{y})\}$ for some quantifier-free formula $\theta$ in the language $\{+,-,\cdot,0,1\}$ of rings with parameters from $k$.
The set $D$ is diophantine or {\em existentially definable} if $\rk_k^\exists(D)<\infty$.
Let $\rk^{\exists,n}(k)$ be the supremum over $\rk_k^\exists(D)$
for all diophantine $D\subseteq k^n$,
and $\rk^\exists(k)$ the supremum over $\rk^{\exists,n}(k)$ for all $n$.
With this, our result can be phrased as follows:

\begin{theorem}\label{thm:main}
$3\leq \rk^\exists(\mathbb{Q}) < \infty$
\end{theorem}

In fact, the proof of the upper bound in Sections~\ref{sec:apply} and~\ref{sec:construct} will not show
$\rk^\exists(\mathbb{Q})=\rk^{\exists,1}(\mathbb{Q})$,
as one would get from an injective polynomial map $\mathbb{Q}^2\rightarrow\mathbb{Q}$,
but $\rk^\exists(\mathbb{Q})\leq 1+\rk^{\exists,3}(\mathbb{Q})$.
Namely,
for every $n$,
we construct and use a polynomial map
$g\colon\mathbb{Q}^n\rightarrow\mathbb{Q}$
that has {\em computably finite fibers}
in the sense that
all of its fibers are finite and
there is an algorithm which on input $z\in \mathbb{Q}$
lists the elements of the fiber $F_z:=\{\mathbf{x}\in\mathbb{Q}^n:g(\mathbf{x})=z\}$
and then halts;
equivalently,
the map $\mathbb{Q}\rightarrow\mathbb{N}$, $z\mapsto |F_z|$ is computable.
We obtain such a polynomial map with computably finite fibers
from the recent abc related height estimates in \cite{BB},
which are deduced from modularity results, following
\cite{Frey,MP,vKK}.

The previously known lower bound was $\rk^\exists(\mathbb{Q})\geq 2$,
which follows immediately from Hilbert's irreducibility theorem, cf.~\cite[Theorem~8.10]{DDF}.
We obtain $\rk^\exists(\mathbb{Q})\geq 3$ in Section~\ref{sec:lower} assuming the correctness of the very recent results on an effective Mordell conjecture and the finiteness of $\Sha$ for elliptic curves.
For the extension of this lower bound to all number fields we also use the recent results on the abc conjecture.

\begin{remark}
Theorem \ref{thm:main} gives an example of a field $k$
with $1<\rk^\exists(k)<\infty$,
cf.~\cite[Question~8.27]{DDF}.
(In fact, $\mathbb{F}_3(t)$ is another example, as follows from the very recent \cite{PV,Fpt}, cf.~\cite[Corollary 8.24]{DDF}.)
It also gives a negative answer to
\cite[Question~8.25]{DDF},
as it follows that,
with $S$ the set of sums of two squares in $\mathbb{Q}$,
$\rk_\mathbb{Q}^\exists(S^n)$ will be strictly smaller than the previously
proven upper bound of $n+1$, for all sufficiently large $n$.
\end{remark}

\begin{remark}
Taking the most recent bounds
$\rk^\exists_\mathbb{Q}(\mathbb{Z})\leq 174$ \cite{Glazer}
and
$\rk^\exists(\mathbb{Z})\leq 10$ \cite{Sun},
one could trace through our proof
to obtain $\rk^\exists(\mathbb{Q})\leq 1+(2\cdot 3+10)\cdot(1+174)=2801$,
but we made no effort in optimizing this,
e.g.~with \cite[Corollary~5.11 and Remark~8.23]{DDF}.
\end{remark}

\section{Applying a polynomial with computably finite fibers}
\label{sec:apply}

\noindent
We first show that having a polynomial with computably finite fibers as defined in the introduction would suffice
to obtain a uniform upper bound on ${\rm rk}^{\exists,n}(\mathbb{Q})$.

\begin{proposition}\label{prop:apply}
If there exists $g\in\mathbb{Q}[X_1,\dots,X_n]$
such that the map $g\colon\mathbb{Q}^n\rightarrow\mathbb{Q}$
has computably finite fibers, then
$\rk_{\mathbb{Q}}^\exists(D)\leq 1+\rk^{\exists,3}(\mathbb{Q})$
for every diophantine $D\subseteq\mathbb{Q}^n$.
\end{proposition}

\begin{proof}
Let $L:=\sum_{i=1}^n Y^{i-1}X_i\in\mathbb{Z}[X_1,\dots,X_n,Y]$,
and for $y\in\mathbb{Q}$ let $L_y\in\mathbb{Q}[X_1,\dots,X_n]$ be the corresponding linear form.
First note that for every finite set $F\subseteq\mathbb{Q}^n$,
$L_y$ is injective on $F$ for all but finitely many $y\in\mathbb{Q}$,
as $L_y(x)=L_y(x')$ for $y\in\mathbb{Q}$, $x,x'\in\mathbb{Q}^n$
implies that $y$ is a root of $\sum_{i=1}^n(x_i-x_i')Y^{i-1}$.
In particular, this applies to each fiber
$F_z:=\{\mathbf{x}\in\mathbb{Q}^n:g(\mathbf{x})=z\}$ of $g$
over $z\in\mathbb{Q}$.
Define
$$
 D' := \left\{ (w,y,z)\in\mathbb{Q}^3 \;:\; L_y\mbox{ is injective on }F_z\mbox{, and }
  w=L_y(\mathbf{x})\mbox{ for some }\mathbf{x}\in F_z\cap D\right\}.
$$
As $D$ is computably enumerable and $g$ has computably finite fibers by assumption,
also $D'$ is computably enumerable,
and hence diophantine by the above mentioned DPRM theorem for $\mathbb{Q}$.
In fact, there is an existential formula $\varphi(w,y,z)$ with at most $\rk^{\exists,3}(\mathbb{Q})$ quantifiers that defines $D'$,
and
$\exists y \varphi(L_y(\mathbf{x}),y,g(\mathbf{x}))$
has then at most $1+\rk^{\exists,3}(\mathbb{Q})$ quantifiers and defines $D$.
Indeed, if $\mathbf{x}\in D$, there is $y\in\mathbb{Q}$ such that $L_y$ is injective on the finite set $F_z$, where $z:=g(\mathbf{x})$, and then
$\varphi(L_y(\mathbf{x}),y,z)$ holds.
Conversely, if $\varphi(L_y(\mathbf{x}),y,g(\mathbf{x}))$ holds for some $y$,
then $\mathbf{x}$ is uniquely determined in the fiber $F_z$ with $z:=g(\mathbf{x})$ by $w:=L_y(\mathbf{x})$,
which implies that $\mathbf{x}\in F_z\cap D\subseteq D$.
\end{proof}

\begin{remark}
A similar use of linear forms to code finite sets can be found in \cite[Lemma~3.4]{BG}.
We observe that for the proof of Proposition \ref{prop:apply} it would suffice that $g$ satisfies the weaker condition that the partial map
$g(\mathbb{Q}^n)\rightarrow\mathbb{N}_{>0}$,
$z\mapsto|F_z|$
is computable
(rather than the map $\mathbb{Q}\rightarrow\mathbb{N}$).
Note that an injective $g$ would trivially satisfy this weaker condition.
\end{remark}

\begin{remark}
This argument is not specific to $\mathbb{Q}$,
and would work just the same for any infinite computable field $k$ with the DPRM property.
It is the proof of existence of a polynomial with computably finite fibers in the next section, where we make heavy use of the arithmetic of $\mathbb{Q}$.
\end{remark}

\section{Constructing a polynomial with computably finite fibers}
\label{sec:construct}

\noindent
Now we construct such a polynomial with computably finite fibers.
Recall the radical ${\rm rad}(n)=\prod_{p|n}p$ of a nonzero integer $n$.
Extending this to $\mathbb{Q}^{\times}$ and ignoring square factors, we write
\[
 {\rm rad}'(x):=\prod_{\substack{v_p(x)\ \mathrm{odd}}}p.
\]
We denote by $h$ the absolute logarithmic height,
i.e.~$h(\frac{a}{b})=\log\max\{|a|,|b|\}$ for $(a,b)=1$.

\begin{theorem}[Bhargava--Burungale]\label{thm:BB}
There are $f\in\mathbb{Z}[X]\setminus\mathbb{Z}$ and a computable function $\eta\colon\mathbb{N}\rightarrow\mathbb{N}$ such that $h(x)\leq \eta({\rm rad}'(f(x)))$ for every $x\in\mathbb{Q}$ with $f(x)\neq0$.
\end{theorem}

\begin{proof}
\cite[Proposition~3.1]{BB} proves this
for the sextic $f=(X^2-1)(X^2-9)(X^2-25)$ in equation~(1.2) of that paper
with $\eta(m)=H\cdot m^{24}$, where $H$ is a not specified constant,
which for our purpose we can assume to be in $\mathbb{N}$.
Note that their $M(x)$ is bounded above by our ${\rm rad}'(f(x))$,
as the product in $M(x)$ runs over fewer primes $p$.
\end{proof}

\begin{lemma}\label{lem:BB}
For every $f$ as in Theorem \ref{thm:BB}, there are $g_1,g_2\in\mathbb{Z}[T]$
such that $g(X,Y):=f(g_1(X))g_2(Y)\in\mathbb{Z}[X,Y]$ gives a map
$\mathbb{Q}^2\rightarrow\mathbb{Q}$ with computably finite fibers.
\end{lemma}

\begin{proof}
Let $g_2:=(T^2+1)^2$, so that $g_2(y)\geq 1$ for all $y\in\mathbb{Q}$.
Without loss of generality, $f$ has positive leading coefficient.
Choose $c\in\mathbb{Z}$ such that $f(x)>0$ for all $x\ge c$, and let
$g_1:=T^2+c$, so that $f(g_1(x))>0$ for all $x\in\mathbb{Q}$.
In particular, we have $g(x,y)>0$ for all $x,y\in\mathbb{Q}$,
so for $z\leq 0$, we can easily computably enumerate the fiber over $z$, which is empty.

Now let $z>0$, and suppose $g(x,y)=z$.
As $v_p(g(x,y))=v_p(f(g_1(x)))+2v_p(y^2+1)$, we get
${\rm rad}'(g(x,y))={\rm rad}'(f(g_1(x)))$,
thus $h(g_1(x))\leq\eta({\rm rad}'(z))$ by Theorem \ref{thm:BB}.
As ${\rm rad}'$ and $\eta$ are computable, the right hand side is computable from $z$.
So enumerating the $w=\pm\frac{a}{b}$ with $a,b\leq\exp({\eta({\rm rad}'(z))})$
and for each such $w$ computing the roots $x,y\in\mathbb{Q}$ of $g_1(x)=w$ and $f(w)g_2(y)=z$,
enumerates all of $g^{-1}(z)$.
\end{proof}

\begin{lemma}\label{lem:2_to_n}
If for $n=2$ there is a polynomial map $\mathbb{Q}^n\rightarrow\mathbb{Q}$ with computably finite fibers, then there is such a map for every $n\geq2$.
\end{lemma}

\begin{proof}
This is clear by induction, starting with $g_2\in\mathbb{Q}[X_1,X_2]$ with computably finite fibers
and defining inductively
$g_{n+1}(X_1,\dots,X_{n+1})=g_2(g_n(X_1,\dots,X_n),X_{n+1})$.
\end{proof}

\begin{proof}[Proof of the upper bound in Theorem~\ref{thm:main}]
Combining Theorem~\ref{thm:BB}, Lemma~\ref{lem:BB} and Lemma~\ref{lem:2_to_n},
we get for every $n$ a polynomial $g_n\in\mathbb{Q}[X_1,\dots,X_n]$
such that $g_n\colon\mathbb{Q}^n\rightarrow\mathbb{Q}$
has computably finite fibers.
By Proposition~\ref{prop:apply}, this implies
$\rk^{\exists,n}(\mathbb{Q})\leq 1+\rk^{\exists,3}(\mathbb{Q})$ for every $n$,
hence
$\rk^{\exists}(\mathbb{Q})\leq 1+\rk^{\exists,3}(\mathbb{Q})<\infty$,
where
$\rk^{\exists,3}(\mathbb{Q})<\infty$
follows from the DPRM property for $\mathbb{Q}$
combined with
\cite[Theorem 4.6]{Pasten}
and
\cite[Corollary 4.12]{DDF}.
\end{proof}

\section{Lower bound from decidability}
\label{sec:lower}

\noindent
We denote by
${\rm Th}_{\exists_n}(k)$ the set of those
sentences true in $k$ that are of the form $\exists x_1,\dots,x_n\psi$ with $\psi$ a quantifier-free formula in the language of rings with parameters from $k$.
When we say that a computable field $k$ has the DPRM property we mean that every subset of $k^m$, for $m\in\mathbb{N}$, that is computably enumerable in the given enumeration of $k$ is definable by an existential formula with parameters from $k$.

\begin{lemma}\label{lem:lower_bound}
Let $k$ be an infinite computable field with the DPRM property.
If ${\rm Th}_{\exists_n}(k)$ is decidable,
then ${\rm rk}^{\exists,1}(k)>n$.
\end{lemma}

\begin{proof}
This is similar to \cite[Remark 8.28]{DDF}.
Since there exist computably enumerable but not decidable subsets of $\mathbb{N}$, the DPRM property implies that there is a $D\subseteq k$
which is existentially definable but not decidable.
If ${\rm rk}^{\exists,1}(k)\leq n$,
then $D$ would be defined by a formula $\varphi(y)$ of the form
$\exists x_1,\dots,x_n\psi(x_1,\dots,x_n,y)$
with $\psi$ quantifier-free with parameters from $k$.
But for each $a\in k$, $\varphi(a)$ is a sentence with at most $n$ existential quantifiers and parameters from $k$, 
and the map $a\mapsto\varphi(a)$ is computable,
so an algorithm that decides ${\rm Th}_{\exists_n}(k)$ would
decide $D$, a contradiction.
\end{proof}

An {\em effective Mordell conjecture} for a number field $k$
is a computable upper bound on the height of $k$-rational points on 
smooth projective geometrically integral curves $C\subseteq\mathbb{P}_k^n$ of genus $g_C>1$ given by their defining equations.
It is equivalent to the statement that there exists an algorithm which on input equations for $C$ lists all the $k$-rational points on $C$ and then stops.

\begin{proposition}\label{prop:decidable}
Let $k$ be a number field.
Then ${\rm Th}_{\exists_2}(k)$ is decidable,
assuming the finiteness of $\Sha(E/k)$ for every elliptic curve $E$ over $k$,
and an effective Mordell conjecture for $k$.
\end{proposition}

\begin{proof}
The decidability of ${\rm Th}_{\exists_2}(k)$ was proven in \cite[Theorems~1.1 and~1.5]{AL} assuming the Hodge, Tate, and Fontaine--Mazur conjectures and the finiteness of $\Sha(E/k)$.
Using effective Mordell, this proof shortens significantly:
By standard arguments, one needs to decide whether an explicitly given smooth projective geometrically integral curve $C$ over $k$ has a $k$-rational point outside an explicitly given finite set $S$.
For genus $g_C=0$, one only needs to distinguish the cases $C(k)=\emptyset$ and $|C(k)|=\infty$, which is classical using the Hasse--Minkowski theorem.
For $g_C>1$, using the effective Mordell conjecture, we can go through the points in $C(k)$ and check if any of them lies outside $S$.
Finally, if $g_C=1$, then $C$ is a torsor under its Jacobian $E$,
and the assertion follows from the finiteness of $\Sha(E/k)$ by standard descent theory \cite[proof of Theorem~5.2, (ii) and (iii)]{Poo06}.
\end{proof}

\begin{theorem}
${\rm rk}^{\exists,1}(k)\geq 3$ for every number field $k$.
\end{theorem}

\begin{proof}
First note that $\mathbb{Z}$ is diophantine in $k$:
For $k=\mathbb{Q}$, this is \cite{Glazer,BB};
for the general case, it is proven in \cite[Corollary~1.5]{BBNumberFields} and \cite[Theorem~B]{JR} (see also \cite[Corollary~1.2]{PVNumberFields} for quadratic number fields) assuming the abc conjecture, which is now proven in \cite[Project~13]{AAC} and \cite[Theorem~B]{OpenAIabc}.
Next, this immediately implies that $k$ has the DPRM property, see \cite[Theorem 4.8 and the proofs of Propositions 4.12 and 4.13]{Pasten}, \cite[Corollary~1.1(1)]{BBNumberFields} or \cite[Corollary~1.2]{JR}.
Finiteness of $\Sha$ and effective Mordell are proven in \cite{OpenAISha} respectively \cite{AAC},
so Proposition \ref{prop:decidable}
implies that ${\rm Th}_{\exists_2}(k)$ is decidable.
Lemma \ref{lem:lower_bound} thus gives that ${\rm rk}^{\exists,1}(k)>2$.
\end{proof}

In particular, $\rk^\exists(k)\geq\rk^{\exists,1}(k)\geq 3$, so taking $k=\mathbb{Q}$ gives the lower bound in Theorem~\ref{thm:main}.

\subsection*{AI disclosure}
\noindent
GPT 6.2-Astra was used to obtain the first proof of the upper bound in Theorem~\ref{thm:main}.
All text in this note was written by the authors,
with the help of GPT 6.2-Astra, 6.3-Astra and Claude Fable 5.2 for proofreading.

\subsection*{Acknowledgements}

\noindent
This work was carried out during a research visit of G.H. to A.F.~at TU Dresden supported by the Sino-German (CSC–DAAD) Postdoc Scholarship Program.
The work was also supported by the Shandong Provincial Natural Science Foundation (Project No. ZR2024QA184).
A.F.~was funded by the Deutsche Forschungsgemeinschaft (DFG, German
Research Foundation) – 590462006.

\end{document}